\documentclass[11pt]{article}
\usepackage{amssymb, amsmath, amsthm, graphicx, hyperref}
\usepackage[left=1in,top=1in,right=1in]{geometry}
\usepackage{tikz}
\date{}
\allowdisplaybreaks
\newcommand{\rot}{\mathop{\circlearrowleft}\nolimits}

\theoremstyle{definition}
\newtheorem{theorem}{Theorem}[section]
\newtheorem{lemma}[theorem]{Lemma}

\counterwithin{equation}{section}

\title{On the Steiner ratio conjecture of Gilbert and Pollak}
\author{Ji Zeng\thanks{Alfréd Rényi Institute of Mathematics, Budapest 1053, Hungary. Supported by ERC Advanced Grants ``GeoScape'', no. 882971 and ``ERMiD'', no. 101054936. Email: {\tt zeng.ji@renyi.hu}.}}
\hypersetup{pdftitle={On the Steiner ratio conjecture of Gilbert and Pollak},pdfauthor={Ji Zeng}}

\begin{document}

\maketitle

\begin{abstract}
Let $P$ be a finite set of points in the Euclidean plane, and let $L_s(P)$ and $L_m(P)$ denote the lengths of a Steiner minimum tree and a minimum spanning tree on $P$, respectively. In 1968, Gilbert and Pollak conjectured that $L_s(P)\geq (\sqrt{3}/2)L_m(P)$. In this paper, we report a proof of this conjecture discovered by ChatGPT.
\end{abstract}

\section{Introduction}

Let $P$ be a set of $n$ points in the Euclidean plane. What is the minimum length of a connected network containing $P$?
If we are only allowed to join pairs of points in $P$ by straight-line segments, then clearly we are asking for the length of a \emph{minimum spanning tree} on $P$. However, if we are allowed to introduce other points, then we can sometimes do better. For example, let $P$ consist of the three vertices of a unit equilateral triangle. A minimum spanning tree on $P$ has length $2$, while joining the three vertices to the center of the triangle gives us a tree of length $\sqrt{3}$. When additional vertices are allowed, we call a shortest tree interconnecting $P$ a \emph{Steiner minimum tree} on $P$. We call the points in $P$ \emph{regular points} and the additional vertices of the tree \emph{Steiner points}. We use $\mathrm{SMT}(P)$ and $\mathrm{MST}(P)$ to denote a Steiner minimum tree and a minimum spanning tree on $P$, respectively, and $l(T)$ to denote the length of a tree $T$.
Let $L_s(P)=l(\mathrm{SMT}(P))$ and $L_m(P)=l(\mathrm{MST}(P))$.
The \emph{Steiner ratio} of the Euclidean plane is defined as
\begin{equation*}
    \rho=\inf_P\frac{L_s(P)}{L_m(P)},
\end{equation*}
where the infimum is taken over all finite sets $P$ of at least two points in the plane.

The above example shows that $\rho\leq \sqrt{3}/2$.
In 1968, Gilbert and Pollak~\cite{GP} conjectured that $\rho=\sqrt{3}/2$.
Chung and Graham~\cite{CG} proved that $\rho\geq 0.824$.
In 1990, Du and Hwang~\cite{DH} announced a proof of the conjecture.
However, gaps in their proof were pointed out by Ivanov and Tuzhilin~\cite{IT}. Recently, Ke, Huang, Shu, He, Gai, and Wang~\cite{Ke} reported a lower bound of $0.8559$. The main result of this paper is the following theorem, which confirms the conjecture.
\begin{theorem}\label{main}
    For every finite nonempty set $P$ of points in the Euclidean plane, we have
    \begin{equation*}
        L_s(P)\geq \frac{\sqrt{3}}{2}L_m(P).
    \end{equation*}
\end{theorem}

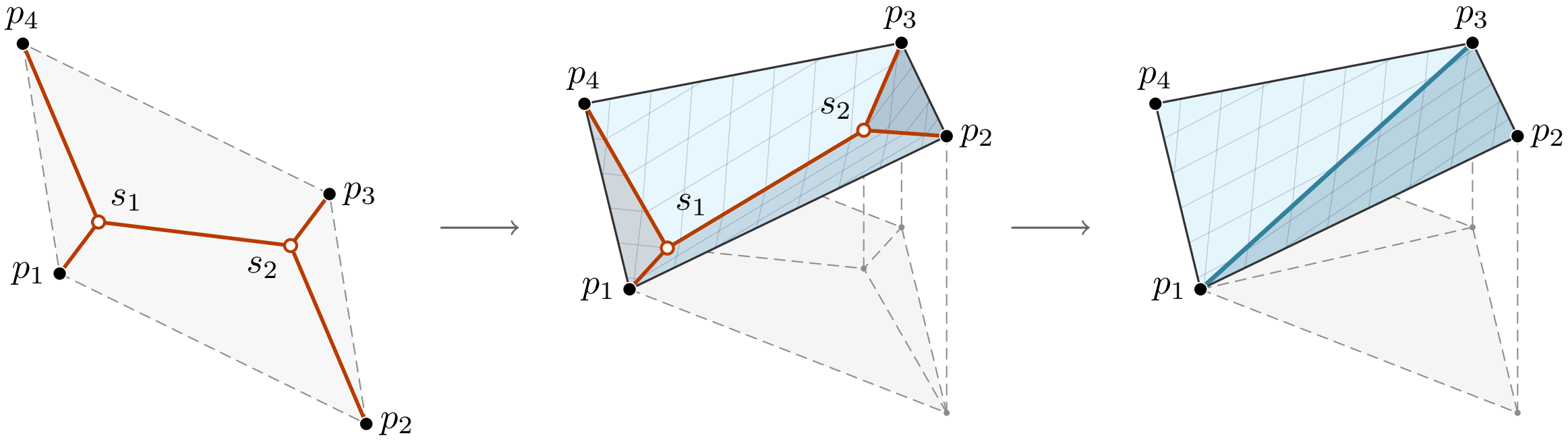
\begin{figure}[!ht]
    \centering
    \begin{tikzpicture}[font=\small,line cap=round,line join=round,
        edge/.style={draw=black!80,line width=.6pt},
        base/.style={draw=black!44,densely dashed,line width=.4pt},
        fold/.style={draw=red!68!yellow!72!black,line width=1.05pt},
        ridge/.style={draw=cyan!55!black,line width=1.25pt},
        mesh/.style={draw=blue!25!black,opacity=.19,line width=.24pt},
        point/.style={fill=black,draw=white,line width=.35pt}]
        \def\vertices#1{%
            \coordinate (p1) at ({-8/sqrt(3)},-2,0);
            \coordinate (p2) at ({12/sqrt(3)},-6,{12*#1});
            \coordinate (p3) at ({8/sqrt(3)},2,{8*#1});
            \coordinate (p4) at ({-12/sqrt(3)},6,0);
            \coordinate (s1) at ({-6/sqrt(3)},0,0);
            \coordinate (s2) at ({6/sqrt(3)},0,{6*#1});}
        \def\boundarypath{(p1)--(p2)--(p3)--(p4)--cycle}
        \def\treepath{(p1)--(s1)--(p4) (s1)--(s2) (p2)--(s2)--(p3)}
        \def\drawtree{%
            \draw[fold] \treepath;
            \foreach \i in {1,2}
                \filldraw[fill=white,fold,line width=.8pt] (s\i) circle (1.7pt);}
        \def\regularpoints{%
            \foreach \i in {1,...,4} \filldraw[point] (p\i) circle (1.9pt);}
        \def\facet#1#2#3#4#5{%
            \begin{scope}
                \fill[#1] #2--cycle;
                \clip #2--cycle;
                \foreach \t in {-6,-4.5,...,6}{
                    \draw[mesh] (\t,-7,{(#3)*(\t)-7*(#4)+(#5)})
                            -- (\t,7,{(#3)*(\t)+7*(#4)+(#5)});
                    \draw[mesh] (-7,\t,{-7*(#3)+(#4)*(\t)+(#5)})
                            -- (7,\t,{7*(#3)+(#4)*(\t)+(#5)});
                }
            \end{scope}}
        \begin{scope}[xshift=-5.6cm,yshift=.1cm,
            x={(.272cm,-.0334cm)},y={(.0334cm,.272cm)}]
            \vertices{0}
            \draw[base,fill=black!3] \boundarypath;
            \drawtree
            \regularpoints
            \node[left] at (p1) {$p_1$};
            \node[right] at (p2) {$p_2$};
            \node[right] at (p3) {$p_3$};
            \node[above] at (p4) {$p_4$};
            \node[above right,inner sep=3pt] at (s1) {$s_1$};
            \node[below left,inner sep=3pt] at (s2) {$s_2$};
        \end{scope}
        \foreach \dx in {0,5.6}{
            \begin{scope}[xshift=\dx cm,yshift=-.14cm,
                x={(.278cm,-.029cm)},y={(.025cm,.219cm)},z={(0cm,.226cm)}]
                \vertices{0}
                \draw[base,fill=black!4] \boundarypath;
                \foreach \v in {p2,p3}{
                    \coordinate (b\v) at (\v);
                    \fill[black!45] (b\v) circle (.85pt);
                }
                \ifdim\dx pt=0pt
                    \coordinate (bs2) at (s2);
                    \draw[base] \treepath;
                    \fill[black!45] (bs2) circle (.85pt);
                \else
                    \draw[base] (p1)--(p3);
                \fi
                \vertices{1}
                \foreach \v in {p2,p3} \draw[base] (b\v)--(\v);
                \ifdim\dx pt=0pt
                    \draw[base] (bs2)--(s2);
                    \facet{cyan!8}{(p3)--(p4)--(s1)--(s2)}{sqrt(3)/2}{.5}{3}
                    \facet{cyan!21!black!20}{(p4)--(p1)--(s1)}{0}{0}{0}
                    \facet{cyan!42!black!34}{(p2)--(p3)--(s2)}{sqrt(3)}{0}{0}
                    \facet{cyan!56!black!23}{(p1)--(p2)--(s2)--(s1)}{sqrt(3)/2}{-.5}{3}
                    \draw[edge] \boundarypath;
                    \drawtree
                    \node[above right,inner sep=2pt,yshift=7pt] at (s1) {$s_1$};
                    \node[above left,inner sep=3pt] at (s2) {$s_2$};
                \else
                    \facet{cyan!9}{(p1)--(p3)--(p4)}{4*sqrt(3)/9}{2/9}{4}
                    \facet{cyan!60!black!29}{(p1)--(p2)--(p3)}{5*sqrt(3)/9}{-2/9}{4}
                    \draw[edge] \boundarypath;
                    \draw[ridge] (p1)--(p3);
                \fi
                \regularpoints
                \foreach \i/\pos in {1/left,2/right,3/above,4/above}
                    \node[\pos] at (p\i) {$p_{\i}$};
            \end{scope}
        }
        \foreach \dx in {-2.8,2.8}
            \draw[->,semithick,black!60] (\dx-.38,.16)--(\dx+.38,.16);
    \end{tikzpicture}
    \caption{A full Steiner tree $T$, its lifting $S$, and its locally convex hull $E$.}
    \label{fig:summary}
\end{figure}

The proof was found by ChatGPT-6.3 Astra. We briefly describe its strategy here. First, we observe that it suffices to prove the inequality for \emph{full} Steiner trees, which are trees with $|P| - 2$ Steiner points. We can realize a full Steiner tree $T$ as the skeleton of a locally convex piecewise linear surface $S$ by lifting its vertices. Keeping the boundary values of $S$ fixed, we take its locally convex hull to obtain another surface $E$, whose skeleton projects to a graph $G$ on the regular points. See Figure~\ref{fig:summary} for an illustration of $T$, $S$, and $E$. Next, we select a random subgraph $G'$ of $G$. On each face $f$ of $E$, we have a gradient vector $v_f\in\mathbb R^2$. We fix a triangular lattice and randomly round each $v_f$ to a vertex of a unit equilateral triangle of the lattice containing $v_f$. We keep an edge of $G$ in $G'$ if and only if the gradients on its two sides are rounded to different lattice points. We show that $G'$ is always connected and spans $P$, and that its expected length is at most $(2/\sqrt{3})l(T)$. The factor $2/\sqrt{3}$ comes from the geometry of unit equilateral triangle. A comparison between the total lengths of $T$ and a spanning tree of $G'$ concludes the proof.

\bigskip \noindent {\bf Acknowledgement.} An earlier draft of this paper generated by AI tools is posted on \cite{Zeng}. The author interpreted the proof and wrote this version mostly in their own words, making some simplifications along the way. Further revisions are planned in the future. After posting the earlier draft, the author learned of other proofs of the conjecture found by AI tools~\cite{Bar,Tan}, which use seemingly different methods.

\section{Set-up}\label{setup}

We recall some well-known properties of a Steiner minimum tree (see, e.g.,~\cite{GP,DH}). First, every Steiner point has degree at least three. Indeed, we may delete a Steiner point of degree one and replace the two edges incident to a Steiner point of degree two by a single segment. Also, any two edges incident to the same vertex of an $\mathrm{SMT}(P)$ form an angle of at least $120^\circ$. Indeed, suppose that $AB$ and $AC$ form an angle $\theta<120^\circ$ at $A$. Take a point $A'$ on the angle bisector at a distance $\epsilon$ from $A$. Replacing $AB$ and $AC$ by $AA'$, $A'B$, and $A'C$ changes the length by $\epsilon(1-2\cos(\theta/2))+o(\epsilon)<0$ for sufficiently small $\epsilon>0$, a contradiction. In particular, at each Steiner point there are exactly three edges, forming angles of $120^\circ$. The tree is also plane, i.e., any two edges meet only at a common endpoint. Otherwise, at a crossing we could introduce a vertex and apply the same argument, and any overlap could be removed to shorten the network.

A Steiner tree is called \emph{full} if it has exactly $n-2$ Steiner points or, equivalently, if every regular point is a leaf. Here, $n$ is the number of regular points. Cutting an $\mathrm{SMT}(P)$ at the regular points of degree at least two, we obtain full Steiner trees $T_1,\dots,T_k$. Let $P_i$ be the set of regular points of $T_i$. Since the union of the $\mathrm{MST}(P_i)$'s connects $P$, we have
\begin{equation}\label{split}
    L_s(P)=\sum_{i=1}^k l(T_i)
    \qquad\text{and}\qquad
    L_m(P)\leq\sum_{i=1}^k L_m(P_i).
\end{equation} Thus, it suffices to show that for every full Steiner tree $T$ on $P$,
\begin{equation}\label{target}
    L_m(P)\leq \frac{2}{\sqrt{3}}l(T).
\end{equation} From now on we fix such a tree $T$ with $n\geq 3$ regular points.

We go around $T$ counterclockwise along the boundary of a sufficiently small neighborhood of $T$, traversing each edge once in each direction. We label the regular points $p_1,\dots,p_n$ in the order in which we encounter them, with $p_1$ following $p_n$.
Let $I_i$ be the part of the walk from $p_i$ to the next regular point $p_{i+1}$, with indices in this walk taken modulo $n$.
It is a simple path in $T$, since the walk never retraces an edge immediately except at a regular point.

For each $i$, let $q_i$ be the unit vector pointing from the neighbor of $p_i$ to $p_i$.
We have
\begin{equation}\label{length}
    \sum_{i=1}^n p_i\cdot q_i=l(T).
\end{equation}
Indeed, for each edge $UV$ with unit direction vector $e$ pointing from $U$ to $V$, write its length as $V\cdot e+U\cdot(-e)$.
Upon summing over the edges, the three terms at each Steiner point cancel.

\section{Lifting}\label{lifting}

We would like to assign a height $h(X)$ to each vertex $X$ of $T$ in such a way that each path $I_i$ lies in a plane after lifting. We denote the lifted point by $\widehat X=(X,h(X))$.

\begin{lemma}\label{heights}
    Let $O$ be a Steiner point of $T$ with neighbors $A,B,C$. For any choice of heights of $O,A,B,C$, there is a unique choice of heights of the remaining vertices of $T$ such that the lifted vertices of each $I_i$ are coplanar.
\end{lemma}
\begin{proof}
    If $A,B,C$ are all regular points, there is nothing to prove. Otherwise, we may assume that $A$ is a Steiner point, and let $X,Y$ be its two other neighbors, labeled so that $B$ and $X$ lie on the same side of the line $OA$. The two sides of $OA$ give the paths $B,O,A,X$ and $C,O,A,Y$, each of which is part of some $I_i$. Thus $\widehat X$ must lie in the plane through $\widehat B,\widehat O,\widehat A$, and $\widehat Y$ must lie in the plane through $\widehat C,\widehat O,\widehat A$, which determines $h(X)$ and $h(Y)$. Since $T$ is connected and acyclic, this process uniquely determines the heights of all vertices. Thus any four consecutive vertices of $I_i$ are coplanar after lifting. Since no three consecutive vertices are collinear, all the lifted vertices of $I_i$ are coplanar.
\end{proof}

Let $A,B,C$ be in counterclockwise order around an arbitrary Steiner point $O$. We choose
\begin{equation}\label{OABC}
    h(O)=h(A)=h(B)=0,\qquad h(C)=\frac{\sqrt{3}}{2}|OC|.
\end{equation}
Thus the height of $C$ is its distance to the line $OA$. By Lemma~\ref{heights}, this determines the lifting of $T$. For each $i$, let $z = b_i(x,y)$ be the affine equation of the plane containing the lifted path $I_i$. In Figure~\ref{fig:summary}, for example, $O=s_1$ and $C=s_2$.

\begin{figure}[!hbp]
    \centering
    \begin{tikzpicture}[font=\small,line cap=round,line join=round,
        tree/.style={draw=black!80,line width=.75pt},
        arc/.style={draw=blue!55!black,line width=1.1pt},
        fold/.style={draw=red!68!yellow!72!black,line width=.74pt},
        mesh/.style={draw=blue!25!black,opacity=.18,line width=.22pt},
        point/.style={fill=black,draw=white,line width=.35pt}]
        \def\placevertices{%
            \coordinate (A) at (8,0,0);
            \coordinate (B) at (-4,4,0);
            \coordinate (O) at (0,0,0);
            \coordinate (Q) at (1,1,-1);
            \coordinate (U) at (1,1,0);
            \coordinate (C) at (-1,-1,1);
            \coordinate (D) at (0,-2,2);
            \coordinate (F) at (9,-2,2);
            \coordinate (G) at (11,0,0);
            \coordinate (J) at (10,1,-1);
            \coordinate (K) at (-3,-1,2);
            \coordinate (L) at (-1,-3,4);
            \coordinate (M) at (10,-3,4);
            \coordinate (N) at (13,0,1);
            \coordinate (P) at (11,2,-1);
        }
        \def\drawtree#1#2{%
            \draw[#1] (O)--(C)--(D)--(F)--(G)--(J)
                (C)--(K) (D)--(L) (F)--(M) (G)--(N) (J)--(P);
            \draw[#2] (A)--(O)--(B) (J)--(Q);}
        \begin{scope}[xshift=-3.36cm,yshift=.75cm,
            x={({-.191cm*sqrt(3)},-.191cm)},y={({.191cm*sqrt(3)},-.573cm)},z={(0cm,0cm)}]
            \placevertices
            \fill[cyan!16] (A)--(O)--(B)--(Q)--cycle;
            \drawtree{tree,black!47}{tree}
            \draw[arc] (A)--(Q)--(B);
            \foreach \v in {A,B,Q}
                \filldraw[point] (\v) circle (1.7pt);
            \filldraw[fill=white,tree] (O) circle (1.55pt);
            \node[above left,inner sep=2pt] at (A) {$A$};
            \node[right] at (B) {$B$};
            \node[below right,inner sep=2pt,yshift=-2pt] at (Q) {$Q$};
            \node[above right,inner sep=2pt,xshift=1pt] at (O) {$O$};
            \path (O)--(Q) node[midway] {$D_i$};
            \path (Q)--(B) node[pos=.365,below,text=blue!55!black,yshift=-.3pt] {$\gamma_i$};
            \path (O)--(B) node[midway,above,yshift=2pt] {$I_i$};
        \end{scope}
        \begin{scope}[xshift=4.71541cm,yshift=.14458cm,
            x={(-.26883cm,-.16754cm)},y={(.48218cm,-.28022cm)},z={(0cm,.53533cm)}]
            \placevertices
            \foreach \v/\a/\b in {B/-4/4,K/-3/-1,L/-1/-3,M/10/-3,N/13/0,P/11/2,Q/1/1}
                \coordinate (b\v) at (\a,\b,-1.7);
            \fill[black!7] (bB)--(bK)--(bL)--(bM)--(bN)--(bP)--(bQ)--cycle;
            \foreach \v in {B,N,P}
                \draw[densely dashed,black!40,thin] (b\v)--(\v);
                        \definecolor{facetLight}{RGB}{231,251,251}
            \definecolor{facetShade}{RGB}{55,123,142}
            \def\facet#1#2#3#4{%
                \begin{scope}
                    \pgfmathsetmacro{\brightness}{%
                        100*max(0,(.915-.35*sqrt(3)*(#2)+.20*(#3))/
                        sqrt(1+3*(#2)^2+(#3)^2))}
                    \fill[facetLight!\brightness!facetShade] #1--cycle;
                    \clip #1--cycle;
                    \foreach \t in {-4.5,-3.25,...,13}
                        \draw[mesh] (\t,-4,{#2*\t-4*(#3)+(#4)})
                            -- (\t,5,{#2*\t+5*(#3)+(#4)});
                    \foreach \t in {-3.75,-3,...,4.5}
                        \draw[mesh] (-5,\t,{-5*(#2)+#3*\t+(#4)})
                            -- (14,\t,{14*(#2)+#3*\t+(#4)});
                \end{scope}}
            \facet{(L)--(D)--(F)--(M)}{0}{-2}{-2}
            \facet{(K)--(C)--(D)--(L)}{-0.5}{-1.5}{-1}
            \facet{(M)--(F)--(G)--(N)}{0.5}{-1.5}{-5.5}
            \facet{(Q)--(J)--(G)--(F)--(D)--(C)--(O)--(A)}{0}{-1}{0}
            \facet{(N)--(G)--(J)--(P)}{0.5}{-0.5}{-5.5}
            \facet{(P)--(J)--(Q)}{0}{0}{-1}
            \facet{(B)--(O)--(C)--(K)}{-0.5}{-0.5}{0}
            \facet{(A)--(O)--(B)--(U)}{0}{0}{0}
            \draw[black!80,line width=.52pt] (B)--(K)--(L)--(M)--(N)--(P)--(Q)--(A);
            \drawtree{fold}{fold}
            \draw[arc] (A)--(U)--(B);
            \draw[densely dashed,thin,black!65] (U)--(Q);
            \filldraw[point] (A) circle (1.7pt) node[above left,inner sep=2pt] {$\widehat A$}
                (B) circle (1.7pt) node[right] {$\widehat B$}
                (Q) circle (1.7pt) node[below,inner sep=3.5pt,xshift=1.5pt] {$\widehat Q$};
            \filldraw[fill=white,tree] (O) circle (1.6pt)
                node[above right,inner sep=4pt,xshift=2pt] {$\widehat O$};
            \filldraw[fill=white,arc,line width=.75pt] (U) circle (1.7pt)
                node[right,inner sep=2pt,yshift=-9pt,xshift=1.5pt] {$\widehat{Q'}$};
        \end{scope}
    \end{tikzpicture}
    \caption{On the left, the region $D_i$ is shaded. Neither $AQ$ nor $BQ$ is an edge of $T$. On the right is the corresponding surface $S$.}
    \label{fig:piece}
\end{figure}
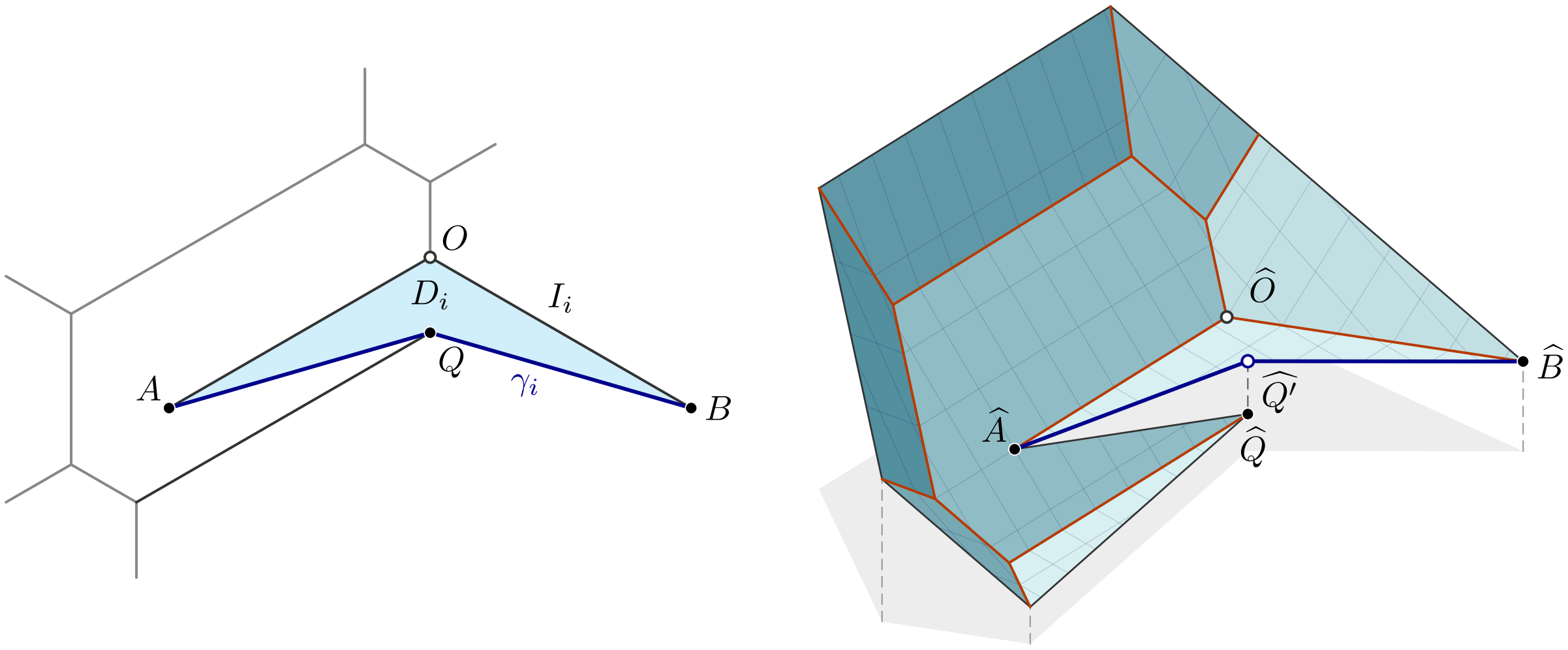

To construct the surface $S$ using pieces of $z=b_i(x,y)$, we need to define the region over which each plane is used. Let $\gamma_i$ be a shortest path from $p_i$ to $p_{i+1}$ among those that meet $T$ only at regular points. Let $D_i$ denote the closed polygonal region bounded by $I_i$ and $\gamma_i$. We obtain $S$ by gluing together the pieces of the planes $z=b_i(x,y)$ over the corresponding regions $D_i$. These regions may overlap, so distinct points of $S$ may have the same projection, as do $\widehat{Q}$ and $\widehat{Q'}$ in Figure~\ref{fig:piece}. To view $S$ as the graph of a function, we glue separate copies of the regions $D_i$ along the common parts of their paths $I_i$ in $T$. The resulting polygonal surface $D$ is topologically a disc. We give it the metric inherited from the regions $D_i$. Then $S$ is the graph of the function $u_0$ on $D$ given by $u_0(X)=b_i(X)$ for $X\in D_i$.

The piece of $S$ over $D_i$ has gradient $y_i=\nabla b_i \in \mathbb{R}^2$. Let $\rot: \mathbb{R}^2 \to \mathbb{R}^2$ be the counterclockwise rotation by $90^\circ$ about the origin. We have the following property for the gradient vectors.
\begin{lemma}\label{initial}
    For every edge $UV$ of $T$ oriented from $U$ to $V$ with unit direction vector $e$, the gradients on its two sides satisfy
    \begin{equation}\label{planes}
        y_{\rm left}-y_{\rm right}=\rot e.
    \end{equation}
    In particular, $u_0$ is locally convex in the interior of $D$ and $S$ bends precisely along the edges of $T$.
\end{lemma}
\begin{proof}
    Let $b_{\rm left}$ and $b_{\rm right}$ be the affine functions on the two sides of $UV$. They agree on $UV$ since both planes contain $\widehat U\widehat V$. Thus the difference of the two gradients is perpendicular to $UV$, so
    \begin{equation}\label{planes0}
        y_{\rm left}-y_{\rm right}=\lambda_{UV}\rot e
    \end{equation} for some $\lambda_{UV}\in\mathbb R$. Reversing the orientation gives $\lambda_{UV}=\lambda_{VU}$.

    Going counterclockwise around a Steiner point, we see that the three gradient differences in~\eqref{planes0} sum to zero. Let $e_1,e_2,e_3$ be the three outgoing unit vectors and let $\lambda_1,\lambda_2,\lambda_3$ be the corresponding coefficients. Hence
    \begin{equation*}
        \lambda_1\rot e_1+\lambda_2\rot e_2+\lambda_3\rot e_3=0.
    \end{equation*} Since $e_1+e_2+e_3=0$ and $e_1,e_2$ are linearly independent, we have $\lambda_1=\lambda_2=\lambda_3$. By connectivity, all the edges $UV$ of $T$ have the same $\lambda_{UV}$. By~\eqref{OABC}, we compute $\lambda_{OA}=1$, which proves~\eqref{planes}.
\end{proof}

Applying~\eqref{planes} to the edge ending at a regular point $p_i$, we have
\begin{equation}\label{increments}
    y_i-y_{i-1}=\rot q_i.
\end{equation} It also follows from~\eqref{planes} that near each edge of $T$, the surface $S$ follows whichever of the two planes is higher, so it bends upwards. Thus $u_0$ is locally convex in the interior of $D$.

Now we define the locally convex hull $E$ of $S$. As we travel along $\partial D$, we mark the endpoints of each $\gamma_i$ and any regular point we encounter in the interior of $\gamma_i$. For example, in Figure~\ref{fig:piece}, we mark the occurrence of $Q$ in the interior of $\gamma_i$. A \emph{chord} of $D$ is a straight-line segment in the intrinsic metric of $D$ that joins two marked points in the interior of $D$. For each triangulation $\mathcal T$ of $D$ with precisely the marked points as vertices, let $u_{\mathcal T}$ agree with $u_0$ at these points and extend it affinely over each triangle. Choose $\mathcal T$ minimizing $\int_D u_{\mathcal T}$ and put $u=u_{\mathcal T}$. Just as $S$ is the graph of $u_0$ over $D$, we take $E$ to be the graph of $u$ over $D$. By definition, $u$ is piecewise linear and agrees with $u_0$ on $\partial D$. It is also easy to check that $u\geq u_0$ on $D$. See Figure~\ref{fig:summary}.
\begin{lemma}\label{envelope}
    The function $u$ is locally convex in the interior of $D$.
\end{lemma}
\begin{proof}
    It suffices to check this along each chord $XY$ of the triangulation $\mathcal T$. Let $XYZ$ and $XYW$ be the two incident triangles. Suppose for a contradiction that $u$ bends downwards along $XY$. That is, $u$ is the minimum of the two distinct affine functions defining the lifted triangles.

    If the two triangles form a strictly convex quadrilateral, replacing $XY$ by $ZW$ in $\mathcal T$ gives a new triangulation $\mathcal T'$ with a smaller integral $\int_D u_{\mathcal T'}$, contradicting the choice of $\mathcal T$. Otherwise, the interior angle of the quadrilateral at one endpoint of $XY$, say $X$, is at least $180^\circ$. Take a sufficiently small closed half-disc centered at $X$ and contained in the quadrilateral so that its diameter $UV$ is transverse to $XY$ and $U$ and $V$ lie in different triangles. Since $u$ bends downwards along $XY$, we have $u(X)>(u(U)+u(V))/2$. However, by Lemma~\ref{initial} and continuity, $u_0$ is convex on this half-disc. Since $X$ is a marked point, we have
    \begin{equation*}
        u(X)=u_0(X)
        \leq\frac{u_0(U)+u_0(V)}{2}
        \leq\frac{u(U)+u(V)}{2},
    \end{equation*} a contradiction.
\end{proof}

Let $\widetilde G$ be the graph drawn in $D$ consisting of the chords in $\mathcal T$ and all the sides of $\partial D$. The chords divide $D$ into triangular faces. On each open face $f$, the function $u$ is affine with gradient $v_f\in\mathbb R^2$. For each boundary side $e$ contained in $\gamma_i$, we formally attach an exterior face $f$ along $e$ and set $v_f=y_i$. In this way, every edge of $\widetilde G$ has a face on each side. Hereafter, unless otherwise specified, by a face we mean either a face of $E$ or an exterior face.

We want to relate face gradients to total lengths. Label the marked points $x_1,\dots,x_m$, where $x_1,\dots,x_n$ correspond to the regular points $p_1,\dots,p_n$ in the order fixed in Section~\ref{setup}. The remaining marked points correspond to occurrences of regular points in the interiors of the paths $\gamma_i$. For $n<j\leq m$, let $p_j$ denote the regular point to which $x_j$ projects and set $q_j=0$. For $j\leq n$, we keep $q_j$ as defined above \eqref{length}. We define a graph $G$ on $P$ by putting an edge between $p_j$ and $p_k$ for each edge $x_jx_k$ of $\widetilde G$, allowing multiple edges. Thus $G$ is the projection of $\widetilde G$ onto the $xy$-plane. For each edge $x_jx_k$ of $\widetilde G$, let $d_{jk}$ denote the Euclidean distance between $p_j$ and $p_k$.

\begin{lemma}\label{weights}
    For every edge $x_jx_k$ of $\widetilde G$ oriented from $x_j$ to $x_k$, we have
    \begin{equation}\label{jump}
        v_{\rm left}-v_{\rm right}=c_{jk}\rot(p_k-p_j),
    \end{equation} for some $c_{jk} = c_{kj} \geq 0$.
    Moreover,
    \begin{equation}\label{energy}
        \sum_{x_jx_k\in E(\widetilde G)}c_{jk}d_{jk}^2=l(T).
    \end{equation}
\end{lemma}
\begin{proof}
    By the same argument as for~\eqref{planes0}, we have $(v_{\rm left}-v_{\rm right})\cdot(p_k-p_j)=0$. It therefore suffices to show that $(v_{\rm left}-v_{\rm right})\cdot\nu\geq 0$ for $\nu=\rot(p_k-p_j)$.
    
    Suppose first that $x_jx_k$ is a chord. Take a point $X$ in its relative interior and consider, in local coordinates, $g(t)=u(X+t\nu)$ for sufficiently small $|t|$. By the local convexity of $u$, the function $g$ is convex. Hence
    \begin{equation*}
        v_{\rm right}\cdot\nu=g'_-(0)\leq g'_+(0)=v_{\rm left}\cdot\nu,
    \end{equation*} as desired. Suppose next that $x_jx_k$ is a boundary side contained in some $\gamma_i$. We may assume that $D$ lies locally to the left of the side. Then $v_{\rm right}=y_i$. Since $u\geq u_0=b_i$ just inside $D$ and $u=u_0$ on the side, we again have $v_{\rm left}\cdot\nu\geq y_i\cdot\nu=v_{\rm right}\cdot\nu$. This proves~\eqref{jump}.

Orient all the edges incident to $x_j$ away from $x_j$ and consider them counterclockwise through the interior angle of $D$ at $x_j$. If $j\leq n$, the first and last boundary sides in this order belong to $\gamma_j$ and $\gamma_{j-1}$, respectively, where $\gamma_0=\gamma_n$ and $y_0=y_n$. When we sum~\eqref{jump} over the incident edges, the left-hand sides add up to $y_{j-1}-y_j=-\rot q_j$ by~\eqref{increments}. If $j>n$, both boundary sides belong to the same arc $\gamma_i$, so the sum is $y_i-y_i=0=-\rot q_j$. Applying $\rot$, we obtain
    \begin{equation*}
        \sum_{k:\,x_jx_k\in E(\widetilde G)}c_{jk}(p_j-p_k)=q_j.
    \end{equation*} When we take the scalar product with $p_j$ and sum over $j$, the two terms from each edge add up to $c_{jk}|p_j-p_k|^2$. Thus
    \begin{equation*}
        \sum_{x_jx_k\in E(\widetilde G)}c_{jk}d_{jk}^2
        =\sum_{j=1}^m p_j\cdot q_j
        =\sum_{j=1}^n p_j\cdot q_j
        =l(T),
    \end{equation*} where the last equality follows from~\eqref{length}.
\end{proof}

\section{Random rounding on a triangular lattice}\label{rounding}

Let $\mathcal U$ be the set of unit direction vectors of the edges of $T$, taking both orientations. By the $120^\circ$ property, $\mathcal U$ consists of six equally spaced vectors on the unit circle. Let $\Lambda$ be the triangular lattice generated by $\rot\mathcal U$. Since the plane through $\widehat O,\widehat A,\widehat B$ is horizontal, one of the $y_i$'s is zero. It follows from~\eqref{increments} that $y_i\in\Lambda$ for every $i$. The face gradients $v_f$, however, need not lie in $\Lambda$. For $X\in\mathbb{R}^2$, let $a_1,a_2,a_3$ be the vertices of a unit equilateral triangle in $\Lambda$ containing $X$. Write $X = \lambda_1a_1+\lambda_2a_2+\lambda_3a_3$ with $\lambda_1+\lambda_2+\lambda_3=1$. Define $\mu_{X} (a_i) = \lambda_i$ for $i=1,2,3$ and $\mu_{X} (a) = 0$ for all other $a\in \Lambda$.

We randomly round each $v_f$ to a point $z_f \in \Lambda$ according to two rules. (i) For any face $f$, $\Pr(z_f = a) = \mu_{v_f}(a)$ for all $a \in \Lambda$. (ii) For any two adjacent faces $f$ and $f'$, $\Pr(z_f=z_{f'}=a)=\min\{\mu_{v_f}(a),\mu_{v_{f'}}(a)\}$ for all $a \in \Lambda$. Such a joint distribution exists because Rule (ii) constrains the pair $z_f,z_{f'}$ only when $f$ and $f'$ are adjacent, and the face adjacency relation is a tree. For each pair of adjacent faces, choose a joint distribution satisfying Rules (i) and (ii). Choose a root and sample its rounded gradient according to Rule (i). Then sample each child's rounded gradient conditionally on its parent's, using the joint distribution chosen for that pair.

\begin{lemma}\label{round}
    Let $f,f'$ be the faces on the two sides of an edge $e$ of $\widetilde G$. Then \begin{equation}\label{probability}
        \Pr(z_f\neq z_{f'})\leq\frac{2}{\sqrt{3}}|v_f-v_{f'}|.
    \end{equation}
\end{lemma}
\begin{proof}
    For any $X,X'\in\mathbb R^2$, let $d(X,X') = \sum_{a\in\Lambda}|\mu_X(a)-\mu_{X'}(a)|/2$. We have \begin{equation*}
        d(X,X') \leq \frac{2}{\sqrt{3}}|X - X'|.
    \end{equation*} Indeed, this inequality is easy to check when $X$ and $X'$ lie in the same closed unit equilateral triangle of $\Lambda$. Otherwise, we divide $XX'$ into segments, each contained in such a triangle, and apply the triangle inequality in the sum.

    By Rule (ii), we can compute
    \begin{align*}
        \Pr(z_f\neq z_{f'}) &= 1 - \sum_{a\in \Lambda} \min\{\mu_{v_f}(a),\mu_{v_{f'}}(a)\}\\
        &= 1 - \sum_{a\in \Lambda} \frac{\mu_{v_f}(a) + \mu_{v_{f'}}(a) - |\mu_{v_f}(a)-\mu_{v_{f'}}(a)|}{2}\\
        &= d(v_f,v_{f'}),
    \end{align*} concluding the proof.
\end{proof}

For each edge $x_jx_k$ of $\widetilde G$, let $f,f'$ be the faces on its two sides. We keep $x_jx_k$ in $\widetilde G'$ if and only if $z_f\neq z_{f'}$. Let $G'$ be the projection of $\widetilde G'$ onto $P$. In the next section, we shall prove that $G'$ is a connected spanning graph on $P$. Write $l(G')$ for the total length of its edges, counted with multiplicity. By~\eqref{probability} and~\eqref{jump},
\begin{equation*}
    \Pr(x_jx_k\in E(\widetilde G'))
    \leq \frac{2}{\sqrt{3}}|v_f-v_{f'}|
    =\frac{2}{\sqrt{3}} c_{jk}d_{jk}.
\end{equation*}
Consequently, by~\eqref{energy},
\begin{equation}\label{expectation}
    \mathbb E[l(G')]
    =\sum_{x_jx_k\in E(\widetilde G)}d_{jk}\Pr(x_jx_k\in E(\widetilde G'))
    \leq\frac{2}{\sqrt{3}}\sum_{x_jx_k\in E(\widetilde G)}c_{jk}d_{jk}^2
    =\frac{2}{\sqrt{3}}l(T).
\end{equation} Thus, a spanning tree $T'$ of some realization $G'$ will prove Theorem~\ref{main}.

\section{Connectivity}\label{connectivity}

Fix any outcome of the random rounding process in the previous section. By Rule (i) of the random rounding, we have $z_f=v_f$ if $v_f\in\Lambda$, and
\begin{equation}\label{small}
        |(z_f-v_f)\cdot e|<\frac{\sqrt{3}}{2}\qquad\text{for every }e\in\mathcal U.
\end{equation}

For a contradiction, suppose that $G'$ has more than one component. Color the vertices of one component of $G'$ black and all other vertices white. We also color vertices of $\widetilde G$ by giving $x_j$ the color of $p_j$. Thus the endpoints of every edge in $\widetilde G'$ have the same color. For some $i<n$, the vertices $x_i$ and $x_{i+1}$ have different colors. Hence, as we travel along $\gamma_i$ from $x_i$ to $x_{i+1}$, we change colors an odd number of times.

Consider a relation (auxiliary graph) among the faces, where two faces are related if they are adjacent and their common edge has endpoints of different colors. In this relation, each triangle has degree zero or two, and each exterior face has degree zero or one. Thus the exterior faces of degree one are paired up by paths in this relation. Since an odd number of these faces lie along $\gamma_i$, one of them is paired with an exterior face along some $\gamma_j$ with $j\neq i$. Consecutive faces on the corresponding path have the same rounded gradient, since their common edge is absent from $\widetilde G'$. This contradicts the following lemma.

\begin{lemma}\label{separation}
    Let $f_1,\dots,f_k$ be faces such that consecutive faces are adjacent and $z_{f_1}=\cdots=z_{f_k}$. If $f_1$ and $f_k$ are exterior faces along sides of $\gamma_i$ and $\gamma_j$, respectively, then $i=j$.
\end{lemma}
\begin{proof}

    Suppose otherwise and choose a shortest such sequence with $i\neq j$. By minimality, the faces are distinct. Since each exterior face is adjacent to only one face, $f_2,\dots,f_{k-1}$ are triangles. As $v_{f_1}=y_i$ and $v_{f_k}=y_j$ both lie in $\Lambda$, we have $y_i = z_{f_1}= z_{f_k} =y_j$. Denote this common gradient by $y_*$.

    We notice that $I_i$ and $I_j$ are disjoint in $T$. Otherwise, they would share an edge, and~\eqref{planes} would give $y_i\neq y_j$. Let $UV$ be the first edge of the unique path in $T$ from $I_i$ to $I_j$, with $U\in I_i$. Let $e$ be the unit vector pointing from $U$ to $V$. Let $D_r,D_s$ be the two regions incident to $UV$. By~\eqref{planes} and the $120^\circ$ property, we can compute
    \begin{equation}\label{firstedge}
        y_r\cdot e = y_s\cdot e = y_*\cdot e + \sqrt{3}/2.
    \end{equation} Denote the value in \eqref{firstedge} by $h$. Let $T_U,T_V$ be the two connected components of $T-UV$ containing $U,V$, respectively. Clearly, $I_i\subseteq T_U$ and $I_j\subseteq T_V$. For each $D_\ell$ satisfying $y_\ell\cdot e<h$, by~\eqref{firstedge}, the path $I_\ell$ does not use $UV$. Thus we can assign to $D_\ell$ the component $T_U$ or $T_V$ containing $I_\ell$. Note that whenever two such discs meet in $D$, they are assigned the same component, as they are glued along a part of $T - UV$.

    Now, we consider a continuous path $\pi$ in the interior of $D$ that starts inside $D_i$, through triangles $f_2,\dots,f_{k-1}$ in that order, and ends inside $D_j$. Every face $f$ that meets $\pi$ satisfies $z_f=y_*$. Hence by~\eqref{small},
    \begin{equation}\label{upper}
        v_f\cdot e<y_*\cdot e+\sqrt{3}/2=h.
    \end{equation} We would like to associate each point on $\pi$ with either $T_U$ or $T_V$. For a point $x$ on $\pi$, we travel in the direction $-e$ and denote by $x_t$ the point reached after traveling a distance $t$. Let $x_\tau$ be the first point at which we hit $\partial D$. Consider the segment from $x_\tau$ to $x_0=x$. Let $D_\ell$ be a disc containing the initial part of this segment and $f$ a triangle containing the final part. We note the fact that a locally convex function on a segment is convex on the whole segment. Comparing the slopes and secants of $u_0$ and $u$ gives \begin{equation*}
        y_\ell\cdot e \leq \frac{u_0(x)-u_0(x_\tau)}{\tau} \leq\frac{u(x)-u(x_\tau)}{\tau} \leq v_f\cdot e<h.
    \end{equation*} Here we used $u_0\leq u$, the equality $u_0(x_\tau)=u(x_\tau)$, and~\eqref{upper}. We associate with $x$ the component assigned to $D_\ell$.

    We claim that this association is locally constant. To this end, consider any $0<t<\tau$ satisfying
    \begin{equation}\label{secant}
        \frac{u_0(x)-u_0(x_t)}{t}<h.
    \end{equation} Such a $t$ exists by continuity, since the inequality holds for $t=\tau$. We observe that the entire segment from $x_t$ to $x_\tau$ is covered by discs $D_{\ell'}$ satisfying $y_{\ell'}\cdot e<h$. Indeed, for any $t\leq s\leq\tau$, let $D_{\ell'}$ be a disc containing the initial part of the segment from $x_s$ to $x$. By convexity of $u_0$ along this segment,
    \begin{equation*}
        y_{\ell'}\cdot e
        \leq\frac{u_0(x)-u_0(x_s)}{s}
        \leq\frac{u_0(x)-u_0(x_t)}{t}<h.
    \end{equation*} Since the segment is connected, all these discs are assigned the same component of $T-UV$, namely the one associated with $x$. Fix such a $t$. As $x'$ approaches $x$ along $\pi$, $x_t'$ approaches $x_t$, so~\eqref{secant} continues to hold. Since the discs are closed and finite in number, for $x'$ sufficiently close to $x$ every disc containing $x_t'$ also contains $x_t$. Thus the assigned component remains the same. See Figure~\ref{fig:perturb}. This proves our claim.

    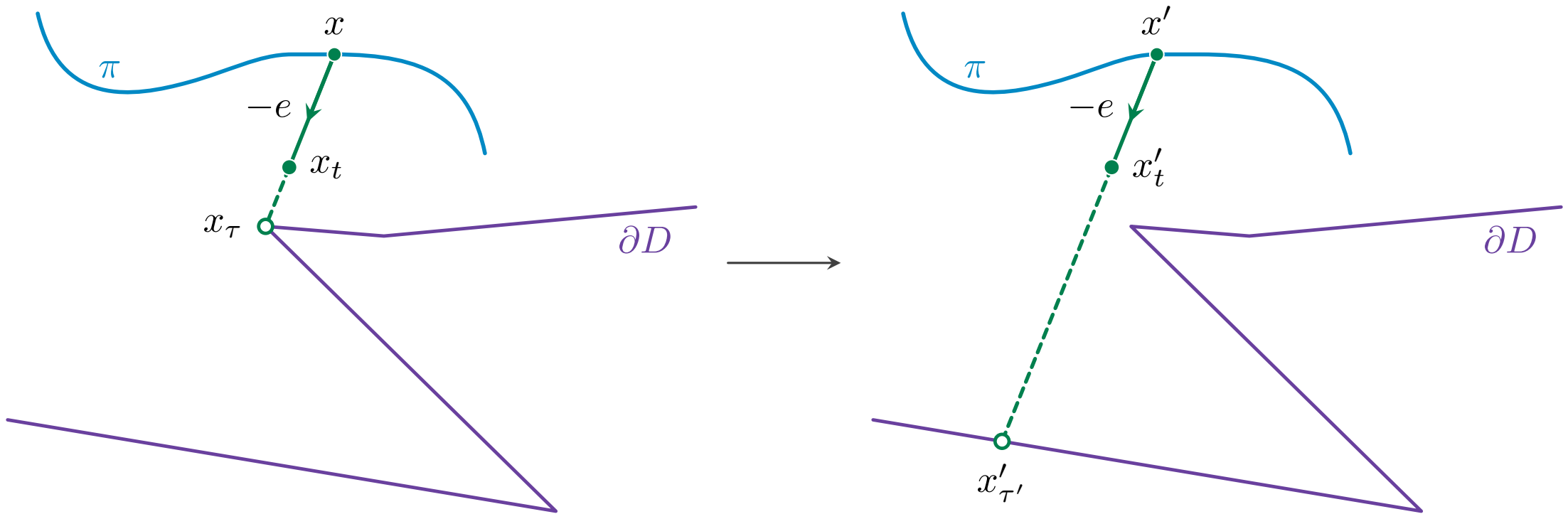
\begin{figure}[htbp]
    \centering
    \begin{tikzpicture}[font=\small,line cap=round,line join=round,
        pathpi/.style={draw=picurve,line width=1.05pt},
        boundary/.style={draw=rim,line width=.9pt},
        ray/.style={draw=travel,line width=1pt},
        raypoint/.style={fill=travel,draw=white,line width=.4pt},
        hit/.style={fill=white,draw=travel,line width=.9pt}]
        \definecolor{picurve}{RGB}{0,137,196}
        \definecolor{rim}{RGB}{105,64,158}
        \definecolor{travel}{RGB}{0,128,78}

        \foreach \dx in {0,8.05}{
            \begin{scope}[xshift=\dx cm]
                \draw[pathpi] (-2.12,1.98)
                    .. controls (-1.92,1.10) and (-1.23,1.20) .. (-.72,1.34)
                    .. controls (-.35,1.44) and (-.06,1.60) .. (.24,1.60)
                    -- (.64,1.60)
                    .. controls (1.51,1.60) and (1.90,1.36) .. (2.04,.68);
                \node[text=picurve,above] at (-1.45,1.25) {$\pi$};

                \draw[boundary] (-2.40,-1.80) -- (2.70,-2.65)
                    -- (0,0) -- (1.10,-.09) -- (4.00,.18);
                \node[text=rim,below] at (3.53,.135) {$\partial D$};

                \ifdim\dx pt=0pt
                    \coordinate (X) at (.64,1.60);
                    \coordinate (Xt) at (.22,.55);
                    \coordinate (H) at (0,0);
                \else
                    \coordinate (X) at (.24,1.60);
                    \coordinate (Xt) at (-.18,.55);
                    \coordinate (H) at (-1.20,-2.00);
                \fi

                \draw[ray] (X) -- (Xt) node[pos=.47,left=1.5pt] {$-e$};
                \path (X) -- (Xt) coordinate[pos=.60] (arrowtip);
                \draw[ray,->,>=stealth] (X) -- (arrowtip);
                \draw[ray,dash pattern=on 2.4pt off 1.8pt] (Xt) -- (H);
                \filldraw[raypoint] (X) circle (1.85pt) (Xt) circle (2.05pt);
                \filldraw[hit] (H) circle (1.85pt);

                \ifdim\dx pt=0pt
                    \node[above=1.5pt] at (X) {$x$};
                    \node[right=1.5pt] at (Xt) {$x_t$};
                    \node[left=2pt] at (H) {$x_\tau$};
                \else
                    \node[above=1.5pt] at (X) {$x'$};
                    \node[right=1.5pt] at (Xt) {$x'_t$};
                    \node[below=2pt] at (H) {$x'_{\tau'}$};
                \fi
            \end{scope}
        }
        \draw[->,>=stealth,semithick,black!75] (4.30,-.34) -- (5.35,-.34);
    \end{tikzpicture}
    \caption{For fixed $t<\tau$, $x_t$ varies continuously with $x$, even though $x_\tau$ may jump.}
    \label{fig:perturb}
    \end{figure}
    
    Consequently, the same component of $T-UV$ is associated with every point on $\pi$. However, at the starting point $x$ of $\pi$, \eqref{secant} holds for all sufficiently small $t>0$, so $T_U$ is associated with the starting point of $\pi$. Similarly, $T_V$ is associated with the ending point of $\pi$, a contradiction.
\end{proof}


\end{document}